\documentclass[11pt,a4paper]{article}
\usepackage[hmargin=24mm,vmargin=26mm]{geometry}
\usepackage[T1]{fontenc}
\usepackage{amsmath,amssymb,amsthm}
\usepackage[authoryear,round]{natbib}
\usepackage[hidelinks]{hyperref}

\hypersetup{
  pdftitle={Admissibility of improved arithmetic p-merging functions},
  pdfauthor={Chikun Li, Ziyi Zhen, Baisuo Jin}
}

\newtheorem{theorem}{Theorem}
\newtheorem{lemma}[theorem]{Lemma}
\newtheorem{proposition}[theorem]{Proposition}
\theoremstyle{definition}
\newtheorem*{remark}{Remark}
\newcommand{\R}{\mathbb R}
\newcommand{\E}{\mathbb E}
\newcommand{\Prob}{\mathbb P}
\newcommand{\Unif}{\operatorname{Unif}}
\newcommand{\Fw}{F_{\mathbf w}}
\allowdisplaybreaks[1]
\title{Admissibility of improved arithmetic p-merging functions}
\author{Chikun Li$^{1}$ \qquad Ziyi Zhen$^{1}$ \qquad Baisuo Jin$^{2,}$%
\thanks{Corresponding author. Email: \href{mailto:jbs@ustc.edu.cn}{\texttt{jbs@ustc.edu.cn}}}\\[6pt]
\small $^{1}$School of Statistics and Applied Mathematics,\\
\small Anhui University of Finance and Economics, Bengbu, 233030, China\\[3pt]
\small $^{2}$Department of Statistics and Finance,\\
\small University of Science and Technology of China, Hefei, 230026, China}
\date{}

\begin{document}
\maketitle

\begin{abstract}
Under arbitrary dependence, improved arithmetic p-merging with
positive weights is admissible exactly when every weight is below
half the total. Equivalently, for each $\alpha\in(0,1)$, one
level-$\alpha$ randomized test maximizes rejection probability
pointwise among those retaining all original rejections.
\end{abstract}

{\small\noindent\textbf{Keywords:} Admissibility, Arbitrary dependence, p-value merging, Randomized tests, Rejection regions\par}

\section{Introduction}

Twice the arithmetic mean of $K\ge2$ p-values, capped at one,
is valid under arbitrary dependence \citep{VW20}. The factor two
cannot be reduced even if permuting the p-values leaves their
joint distribution unchanged \citep{CK23}. For $K\ge3$ and positive
p-values, one can improve this rule by truncating each p-value
at the test level before averaging \citep{VWW22}. We ask when the
improved rule is admissible, that is, when no other p-merging
function can give a smaller value at one point without giving a
larger value elsewhere.

For positive weights, Theorem~\ref{thm:main} shows that the improved
rule is admissible if and only if the largest weight is less than
half the total. With equal weights, this condition holds for every
$K\ge3$, confirming the conjecture of
\citet[Section~11, p.~374]{VWW22}.
Repeating p-values to assign weights preserves validity but
can destroy admissibility, as in the equal-weight combination
of $p_1,p_1,p_2,p_3$, where $p_1$ receives half the total weight.

When the rule is admissible, adding even one point to its rejection
region violates the level constraint. At the same level, a randomized
test can still preserve all original rejections and reject with
positive probability at some other points \citep{GWR25,XR}.
Proposition~\ref{prop:random} shows that one such test maximizes
rejection probability at every point if and only if the rule is
admissible.

\section{Admissibility and optimal randomization}\label{sec:results}

A p-variable is a random variable $P$ in $[0,1]$ satisfying
$\Prob(P\le t)\le t$ for every $0<t<1$. Thus rejecting when
$P\le t$ gives a test of level $t$. Fix $K\ge2$ and let
$\mathbf P=(P_1,\ldots,P_K)$ be a vector of p-variables
with observed values $\mathbf p=(p_1,\ldots,p_K)$.
We allow arbitrary dependence among the $P_i$.

To ensure that rejection probabilities are defined, we require
$F:[0,1]^K\to[0,1]$ to be Borel measurable, meaning that each
set $\{\mathbf p:F(\mathbf p)\le t\}$ is Borel. We call $F$
coordinatewise nondecreasing if increasing any one $p_i$ with
the others fixed cannot lower $F(\mathbf p)$.

A coordinatewise nondecreasing $F$ is a p-merging function
if $F(\mathbf P)$ is a p-variable for every such $\mathbf P$.
Write $G\le F$ if
$G(\mathbf p)\le F(\mathbf p)$ for every $\mathbf p$. We call $F$
admissible if the only p-merging function $G$ satisfying
$G\le F$ is $F$ itself \citep[Section~2]{VWW22}.

Let $\mathbf w=(w_1,\ldots,w_K)$ with $w_i>0$ and
$\sum\limits_{i=1}^{K}w_i=1$. Write $w_*=\max\limits_{1\le i\le K}w_i$
for the largest weight and $\mathcal Z$ for the set of vectors
in $[0,1]^K$ with at least one zero coordinate.
At level $0<\alpha<1$, truncate each $p_i$ at $\alpha$ by taking
$p_i\wedge\alpha=\min\{p_i,\alpha\}$. Write $x_+=\max\{x,0\}$ and set
\[
 s_\alpha(\mathbf p)
 =2\sum\limits_{i=1}^{K} w_i(1-p_i/\alpha)_+
 =2-\frac{2}{\alpha}\sum\limits_{i=1}^{K} w_i(p_i\wedge\alpha).
\]
Thus the truncated weighted mean is at most $\alpha/2$ if and
only if $s_\alpha(\mathbf p)\ge1$. Define the improved arithmetic
p-merging function with weights $\mathbf w$ by
\begin{equation}\label{eq:F}
 \Fw(\mathbf p)=
 \begin{cases}
  0, & \mathbf p\in\mathcal Z,\\
  \inf\{\alpha\in(0,1):s_\alpha(\mathbf p)\ge1\},
       & \mathbf p\notin\mathcal Z.
 \end{cases}
\end{equation}
Here we take $\inf\varnothing=1$. For positive p-values,
$s_\alpha(\mathbf p)$ is continuous and nondecreasing in $\alpha$
and vanishes for $\alpha\le\min\limits_{1\le i\le K}p_i$.
Hence the rejection region $A_\alpha$ of $\Fw$ at level $\alpha$ is
\begin{equation}\label{eq:A}
 A_\alpha=\{\mathbf p:\Fw(\mathbf p)\le\alpha\}
 =\mathcal Z\cup\{\mathbf p:s_\alpha(\mathbf p)\ge1\}.
\end{equation}
For $K\ge3$, equal weights give $F^*_{1,K}$ of
\citet[Theorem~8.2]{VWW22}.

Including $\mathcal Z$ in \eqref{eq:A} makes the merged value
zero whenever any p-value is zero \citep[see Proposition~2.2]{VWW22}.
For three equal weights, $s_\alpha(0,1,1)=2/3<1$ at every level
but $\Fw(0,1,1)=0$.
By \eqref{eq:A}, each $A_\alpha$ is closed, and reducing any
p-value preserves rejection. Thus $\Fw$ is Borel measurable
and coordinatewise nondecreasing.

Write $\mathbf1_B$ for the indicator of $B$, equal to one on $B$
and zero elsewhere. Since $\Prob(P_i=0)\le t$ for all $0<t<1$,
$\Prob(\mathbf P\in\mathcal Z)=0$. Hence \eqref{eq:A} gives
$\mathbf1_{A_\alpha}(\mathbf P)\le s_\alpha(\mathbf P)$ with
probability one. Write
$(\alpha-P_i)_+=\int_0^\alpha\mathbf1_{\{P_i\le t\}}\,dt$.
The integrand is nonnegative, so we can interchange expectation
and integration to obtain
\begin{equation}\label{eq:valid}
 \Prob(\mathbf P\in A_\alpha)
 \le \E s_\alpha(\mathbf P)
 =\frac{2}{\alpha}\sum\limits_{i=1}^{K} w_i\int_0^\alpha\Prob(P_i\le t)\,dt
 \le \alpha .
\end{equation}
Thus $\Fw$ is a p-merging function for all positive weights.

\begin{theorem}\label{thm:main}
The function $\Fw$ is admissible if and only if $w_*<1/2$.
In particular, $F^*_{1,K}$ is admissible for every $K\ge3$.
\end{theorem}

To see how rejection regions enter the proof, suppose a
p-merging function $G$ satisfies $G\le\Fw$. Then
$A_\alpha\subseteq\{G\le\alpha\}$ at every level. If
$G(\mathbf p)<\Fw(\mathbf p)$, the inclusion is strict at
any level between these two values.

For a Borel set $B\subseteq[0,1]^K$, write
$V(B)=\sup\limits_{\mathbf P}\Prob(\mathbf P\in B)$, where the
supremum is over all joint distributions of p-variables.
We will show that if $w_*<1/2$, no enlargement of $A_\alpha$
preserves level $\alpha$. More precisely, for every $0<\alpha<1$,
\begin{equation}\label{eq:maximal}
 A_\alpha\subseteq B,\qquad V(B)\le\alpha
 \quad\Longrightarrow\quad B=A_\alpha .
\end{equation}
In fact, if $B$ strictly contains $A_\alpha$, then
$\Prob(\mathbf P\in B)>\alpha$ for some vector $\mathbf P$
of p-variables taking only finitely many values.

When $w_*<1/2$, \eqref{eq:maximal} rules out adding even one
point to $A_\alpha$ at level $\alpha$. Can a randomized test
at the same level preserve every rejection in $A_\alpha$ and
still reject with positive probability at some points outside it?

Fix $0<\alpha<1$. A randomized test is a Borel function
$\varphi:[0,1]^K\to[0,1]$ giving the probability of rejection
at each observed $\mathbf p$. Let $\mathcal T_\alpha$ consist
of the tests satisfying
\[
 \varphi(\mathbf p)=1\quad(\mathbf p\in A_\alpha),\qquad
 \E\varphi(\mathbf P)\le\alpha .
\]
The first condition preserves every rejection of $\Fw$.
The second controls the overall rejection probability for every
joint distribution of p-variables. Imposing it only when
$\mathbf P$ takes finitely many values gives $\mathcal T_\alpha^{\mathrm{fin}}$.

We seek a test that maximizes rejection probability at every point.
A test $\psi$ in a class is its greatest element if $\varphi\le\psi$
for every $\varphi$ in that class.

For positive p-values, \eqref{eq:A} compares $s_\alpha(\mathbf p)$
with one. Following \citet{XR} and
\citet[Theorems~3.11 and~3.13]{GWR25}, replace this threshold by
$U\sim\Unif(0,1)$ independent of $\mathbf P$. Reject when
$U\le s_\alpha(\mathbf p)$ and always reject if any p-value
is zero. This gives the test
\begin{equation}\label{eq:random}
 \varphi_\alpha^*(\mathbf p)=
 \begin{cases}
  1,&\mathbf p\in\mathcal Z,\\
  s_\alpha(\mathbf p)\wedge1,&\mathbf p\notin\mathcal Z.
 \end{cases}
\end{equation}
This test rejects with certainty on $A_\alpha$ and with
probability $s_\alpha(\mathbf p)$ elsewhere.

\begin{proposition}\label{prop:random}
For each $0<\alpha<1$, the class $\mathcal T_\alpha$ has a
greatest element if and only if $w_*<1/2$. The same holds for
$\mathcal T_\alpha^{\mathrm{fin}}$. When $w_*<1/2$, the greatest
element of both classes is $\varphi_\alpha^*$ in \eqref{eq:random}.
\end{proposition}

\begin{samepage}
For example, if all p-values equal $3\alpha/4$, then
$s_\alpha(\mathbf p)=1/2$ regardless of the weights. Thus $\Fw$
does not reject, while $\varphi_\alpha^*$ rejects with probability
$1/2$. If $w_*<1/2$, Proposition~\ref{prop:random} shows that no
test in $\mathcal T_\alpha$ can reject with higher probability at
this point. If $w_j\ge1/2$ for some $j$, consider instead the test
that rejects if $p_j\le\alpha$ or any p-value is zero. This test
also belongs to $\mathcal T_\alpha$ and rejects here with certainty.
\par\end{samepage}

\section{Proofs of the main results}\label{sec:proof}

We first prove Proposition~\ref{prop:random} and then deduce
Theorem~\ref{thm:main}. The link is that $\varphi_\alpha^*$
is strictly less than one outside $A_\alpha$. Thus if it is
the greatest element, no test in $\mathcal T_\alpha$ can
reject with certainty at any point outside $A_\alpha$.

Fix $0<\alpha<1$. For $w_*<1/2$, the key step is to show that
every $\varphi\in\mathcal T_\alpha^{\mathrm{fin}}$ satisfies
$\varphi(\mathbf p)\le s_\alpha(\mathbf p)$ for positive p-values.
Each term of $s_\alpha$ depends on just one $p_i$, so we first
seek an upper bound of this form. For related bounds see
\citet[Proposition~4.1]{VWW22} and \citet[Theorem~1]{C26}.

Let $\mathcal G(\varphi)$ consist of tuples $g=(g_1,\ldots,g_K)$
of nonincreasing functions $g_i:[0,1]\to[0,\infty]$ satisfying,
for every $\mathbf p\in[0,1]^K$,
\[
 \sum\limits_{i=1}^{K} g_i(p_i)\ge\varphi(\mathbf p).
\]
Write $C(g)=\sum\limits_{i=1}^{K}\int_0^1 g_i(t)\,dt$.
Since $g_i$ is nonincreasing, for each $a\ge0$ the set
$\{t:g_i(t)>a\}$ is empty or an interval starting at zero.
By definition, the probability that $P_i$ lies in such an interval
is at most its length. Integrating over $a\ge0$ gives
\[
 \E\varphi(\mathbf P)\le\sum\limits_{i=1}^{K}\E g_i(P_i)
 \le\sum\limits_{i=1}^{K}\int_0^1 g_i(t)\,dt=C(g).
\]
Thus $C(g)\le\alpha$ for some $g\in\mathcal G(\varphi)$ suffices
to control the level. We now prove the converse.

\begin{lemma}\label{lem:covering}
If $\E\varphi(\mathbf P)\le\alpha$ for every vector $\mathbf P$
of p-variables taking only finitely many values, then there
exists $g\in\mathcal G(\varphi)$ with $C(g)\le\alpha$.
\end{lemma}

\begin{proof}
First bound $\varphi$ only on a nonempty finite set $S\subseteq[0,1]^K$.
Assign probability $m_{\mathbf p}$ to each $\mathbf p\in S$ and set
$T_i=\{p_i:\mathbf p\in S\}\cup\{1\}$. Maximizing the contribution of
these points to the rejection probability under the constraints
for p-variables gives the linear program
\[
 \max\limits_{m_{\mathbf p}\ge0}
    \sum\limits_{\mathbf p\in S}m_{\mathbf p}\varphi(\mathbf p)
 \qquad\text{subject to}\qquad
 \sum\limits_{\mathbf p\in S:\,p_i\le t}m_{\mathbf p}\le t
 \quad(t\in T_i,\ 1\le i\le K).
\]
The constraints at $t=1$ bound the total probability by one.
Place the remainder at $\mathbf1=(1,\ldots,1)$. Since the distribution
function of $P_i$ can increase only at points of $T_i$, the
constraints ensure that each $P_i$ is a p-variable. As
$\varphi\ge0$, the objective is at most $\E\varphi(\mathbf P)\le\alpha$.

Multiply each constraint by $y_{it}\ge0$ and add. If each
$m_{\mathbf p}$ has coefficient at least $\varphi(\mathbf p)$
on the left, the right side bounds the objective from above.
By strong duality for linear programs, we can obtain the exact
maximum this way. Hence there exist $y_{it}\ge0$ satisfying
\[
 \sum\limits_{i=1}^{K}\sum\limits_{t\in T_i}t y_{it}\le\alpha,\qquad
 \sum\limits_{i=1}^{K}\sum\limits_{t\in T_i:\,t\ge p_i}y_{it}\ge\varphi(\mathbf p)
 \quad(\mathbf p\in S).
\]
Set $g_i(u)=1\wedge\sum\limits_{t\in T_i:\,t\ge u} y_{it}$.
Each $g_i$ is nonincreasing. Capping the sums at one preserves
the bound on $S$ since $\varphi\le1$. Before truncation each
$y_{it}$ contributes on $[0,t]$, so
$C(g)\le\sum\limits_{i=1}^{K}\sum\limits_{t\in T_i}t y_{it}\le\alpha$.

To bound $\varphi$ everywhere with the same functions, we use
a consequence of the product compactness theorem. Suppose the
unknowns lie in $[0,1]$ and each linear inequality involves only
finitely many unknowns and allows equality. If every finite
collection has a common solution, so does the whole system.

With the values $g_i(t)$ as unknowns, both monotonicity and the
bound at each $\mathbf p$ are inequalities of this kind.
For these $[0,1]$-valued nonincreasing functions, $C(g)\le\alpha$
is equivalent to
\[
 \frac1n\sum\limits_{i=1}^{K}\sum\limits_{k=1}^{n}g_i(k/n)\le\alpha
 \qquad(n=1,2,\ldots).
\]
Indeed, divide $[0,1]$ into $n$ equal intervals. Using the right
endpoints as above gives a lower bound on $C(g)$ and using the
left endpoints gives an upper bound. The difference is
$\sum\limits_{i=1}^{K}(g_i(0)-g_i(1))/n\le K/n$, which tends to zero.

For any finite collection of inequalities, take a nonempty
finite $S$ containing all points $\mathbf p$ appearing in them.
Our construction on $S$ satisfies this collection. Hence one
tuple satisfies all the requirements.
\end{proof}

For $\varphi\in\mathcal T_\alpha^{\mathrm{fin}}$ we have
$\varphi\ge\mathbf1_{A_\alpha}$, so the functions from
Lemma~\ref{lem:covering} sum to at least one on $A_\alpha$.
We will show that for $w_*<1/2$, this lower bound and
$C(g)\le\alpha$ determine each nonnegative nonincreasing
$g_i$ on $(0,1]$.

At a point of $A_\alpha$ where the sum equals one, changing
two coordinates while staying in $A_\alpha$ cannot decrease
the sum of the corresponding terms. After a change of variables,
we will consider moves of the form $(u,v)\mapsto(u+h,v-h)$.
The next lemma shows how such comparisons at sufficiently many
starting points determine the form of the functions.
For related functional equations see \citet{LS20}.

\begin{samepage}
\begin{lemma}\label{lem:transfer}
Let $I,J$ be nonempty open intervals and $D\subseteq I\times J$
an open set whose two coordinates range over $I$ and $J$,
respectively. Let $E\subseteq D$ be dense in $D$, meaning that
every nonempty open rectangle in $D$ meets $E$.
Suppose $f:I\to\R$ and $g:J\to\R$ are nondecreasing and satisfy,
for every $(u,v)\in E$ and every $h$ with $(u+h,v-h)\in I\times J$,
\begin{equation}\label{eq:move}
 f(u)+g(v)\le f(u+h)+g(v-h).
\end{equation}
Then $f(x)=a+\gamma x$ and $g(y)=b+\gamma y$ for some constants
$a,b,\gamma$.
\end{lemma}
\end{samepage}

\begin{proof}
We first prove continuity. Fix $(x,y)\in D$. To bound a possible
jump of $f$ at $x$ by an increment of $g$ strictly to the left of
$y$, choose for each sufficiently small $\delta>0$ a point
\[
 (u,v)\in E\cap\bigl((x,x+\delta)\times(y-2\delta,y-\delta)\bigr).
\]
For small enough $\delta$ the rectangle lies in $D$, so such
a point exists. Then $u-\delta<x<u$ and $v<v+\delta<y$.
Write $f(x-)$ and $f(x+)$ for the left and right limits of
$f$ at $x$, and similarly for $g$. By monotonicity and
\eqref{eq:move} with $h=-\delta$,
\[
 0\le f(x+)-f(x-)
 \le f(u)-f(u-\delta)
 \le g(v+\delta)-g(v)
 \le g(y-)-g(y-2\delta).
\]
Since $g(y-2\delta)\to g(y-)$ as $\delta\downarrow0$, the last
bound tends to zero even if $g$ jumps at $y$. Thus $f(x+)=f(x-)$
and monotonicity gives continuity at $x$. As $x$ ranges over $I$,
this proves continuity on $I$. Interchanging the coordinates
gives continuity of $g$ on $J$.

Now suppose that both $(x,y)$ and $(x+h,y-h)$ lie in $D$.
Neither point need belong to $E$. Keeping $h$ fixed, approximate
$(x,y)$ by points of $E$. Their translates by $(h,-h)$ eventually
lie in $I\times J$. Apply \eqref{eq:move} along this sequence and
use continuity to obtain $f(x)+g(y)\le f(x+h)+g(y-h)$.
For the reverse inequality, approximate $(x+h,y-h)$ by a separate
sequence in $E$ and take the step $-h$. Thus
\begin{equation}\label{eq:increments}
 f(x+h)-f(x)=g(y)-g(y-h).
\end{equation}

To compare adjacent increments of $f$, take an open square
$I_0\times J_0\subseteq D$ and let $x-h,x,x+h\in I_0$ with $h>0$.
Let $y$ be the midpoint of $J_0$. Since $2h$ is smaller than
the side length, $y-h$ also lies in $J_0$.
Apply \eqref{eq:increments} from $(x-h,y)$ to $(x,y-h)$ and from
$(x,y)$ to $(x+h,y-h)$. Both comparisons use the same $y$ and $h$,
so
\[
 f(x)-f(x-h)=g(y)-g(y-h)=f(x+h)-f(x).
\]
This gives the midpoint identity $2f(x)=f(x-h)+f(x+h)$.
Repeatedly bisect any closed interval $[r,s]$ in $I_0$.
At each division point $t$, the identity puts $(t,f(t))$ on the
line joining $(r,f(r))$ and $(s,f(s))$. These points $t$ are dense
in $[r,s]$, so continuity gives the same conclusion throughout
$[r,s]$. Thus the graph of $f$ on $I_0$ is a straight line.

Since $D$ is open and its first coordinate ranges over $I$, such
intervals $I_0$ cover $I$. Any closed subinterval of $I$ can be
covered by finitely many of them with successive overlaps.
Lines agreeing on an overlap coincide, so $f$ has the same slope
and intercept throughout $I$. The same holds for $g$ on $J$.
Taking $h\ne0$ in \eqref{eq:increments} shows that the slopes agree.
\end{proof}

Suppose $w_*<1/2$. To apply Lemma~\ref{lem:transfer} we need
enough points where the $g_i$ sum to one. Let
$\mathbf U=(U_1,\ldots,U_K)$ with each $U_i$ uniform on $(0,1)$.
Choose their joint distribution so that the weighted sum is always
$1/2$ \citep[Theorem~3.1]{WW16}. For equal weights, see \citet{EH06}. Then $s_\alpha(\alpha\mathbf U)=1$,
so $\alpha\mathbf U\in A_\alpha$. We will see in the proof of
Proposition~\ref{prop:certificates} that if
$g\in\mathcal G(\mathbf1_{A_\alpha})$ and $C(g)\le\alpha$,
the $g_i(\alpha U_i)$ sum to one almost surely.

Put $b_i=2w_i$, $I_i=(0,b_i)$ and $s_i(t)=b_i(1-t/\alpha)_+$,
so $s_\alpha(\mathbf p)=\sum\limits_{i=1}^{K} s_i(p_i)$.
We first construct $X_i$ uniform on $I_i$ with sum one, then
set $U_i=1-X_i/b_i$. To obtain the dense set in
Lemma~\ref{lem:transfer}, we need more than a fixed sum.
For certain pairs $(X_i,X_j)$, every nonempty open rectangle
in a planar open set must have positive probability.

Choose planar vectors $v_i$ of lengths $w_i$ with
$\sum\limits_{i=1}^{K}v_i=0$ and at least two vectors nonparallel.
Start with side lengths $w_i$. While $m\ge4$ lengths remain,
the two shortest sum to at most $2/m\le1/2$. Equality with
$1/2$ requires four equal lengths, which form a square. Otherwise
replace the two shortest by their sum and repeat. If three lengths
remain, each is less than half the perimeter, so they form a
triangle. Orient the sides around the polygon and undo the
mergers by splitting sides along their directions. The resulting
vectors form a closed path and hence sum to zero.

Let $Z$ consist of the first two coordinates of a point drawn
uniformly from the unit sphere in $\R^3$. Set $L_i(z)=w_i+v_i^\top z$
and $X_i=L_i(Z)$. Rotating the coordinate axes leaves the uniform
distribution on the sphere unchanged. Thus $v_i^\top Z/w_i$
has the same uniform distribution on $(-1,1)$ as the third
coordinate \citep[see][]{DL15,PW11}. It follows that $X_i\sim\Unif(0,b_i)$.
Since $\sum\limits_{i=1}^{K} v_i=0$, we have $\sum\limits_{i=1}^{K} X_i=1$. Hence
\begin{equation}\label{eq:U}
 U_i=1-X_i/b_i\sim\Unif(0,1),\qquad
 \sum\limits_{i=1}^{K} w_i U_i=1/2 .
\end{equation}
Consider a pair for which $v_i,v_j$ are nonparallel. Then
$L_i(z)$ and $L_j(z)$ determine $z$ uniquely. As $z$ ranges
over the open unit disk, $(L_i(z),L_j(z))$ ranges over an open
elliptical region $D_{ij}$ with coordinates ranging over $I_i,I_j$.

Take any nonempty open rectangle in $D_{ij}$. The points $z$
that map into this rectangle form a nonempty open subset of the
disk. The part of the sphere above this set has positive area,
so $(X_i,X_j)$ falls in the rectangle with positive probability.

\begin{proposition}\label{prop:certificates}
If $w_*<1/2$, the minimum of $C(g)$ over
$g\in\mathcal G(\mathbf1_{A_\alpha})$ is $\alpha$.
A tuple $g$ attains this minimum if and only if
\begin{equation}\label{eq:unique}
 g_i(t)=2w_i(1-t/\alpha)_+\quad(0<t\le1),\qquad
 g_i(0)\in[1,\infty]\quad(1\le i\le K).
\end{equation}
\end{proposition}

\begin{proof}
For $g$ as in \eqref{eq:unique}, each $g_i$ is nonincreasing
since $2w_i<1$. By \eqref{eq:A}, $g\in\mathcal G(\mathbf1_{A_\alpha})$.
The integral of $g_i$ equals $\alpha w_i$, so $C(g)=\alpha$.

Conversely, let $g\in\mathcal G(\mathbf1_{A_\alpha})$. By \eqref{eq:U},
\[
 s_i(\alpha U_i)=b_i(1-U_i)=X_i,\qquad
 s_\alpha(\alpha\mathbf U)=\sum\limits_{i=1}^{K} X_i=1 .
\]
Thus $\alpha\mathbf U\in A_\alpha$ almost surely. The bound
on $A_\alpha$ holds at every point, so we can substitute
$\alpha\mathbf U$ even though its coordinates are not p-variables.
Taking expectations using the uniform distribution of each $U_i$ gives
\[
 1\le \E\sum\limits_{i=1}^{K} g_i(\alpha U_i)
 =\frac{1}{\alpha}\sum\limits_{i=1}^{K}\int_0^\alpha g_i(t)\,dt
 \le C(g)/\alpha .
\]
This proves the lower bound $C(g)\ge\alpha$.

Now let $C(g)=\alpha$. Equality in the last bound gives
$\int_\alpha^1 g_i(t)\,dt=0$ for each $i$. Since $g_i$ is
nonnegative and nonincreasing, it vanishes on $(\alpha,1]$.
Equality in the first bound means that the sum of the
$g_i(\alpha U_i)$ has expectation one. Since this sum is at
least one almost surely, it equals one almost surely.

To compare two coordinates as in Lemma~\ref{lem:transfer},
write $x_i=s_i(p_i)$. For $0<x_i<b_i$ this gives
$p_i=\alpha(1-x_i/b_i)$. At $x_i=0$, any $p_i\ge\alpha$ will
do. We take $p_i=1$ since we already know that $g_i(1)=0$.
Set $f_i(0)=g_i(1)=0$ and write
\[
 f_i(x)=g_i\bigl(\alpha(1-x/b_i)\bigr)\quad(x\in I_i),\qquad
 H=\Bigl\{x\in\prod\limits_{i=1}^{K}[0,b_i):\sum\limits_{i=1}^{K} x_i=1\Bigr\}.
\]
Each $f_i$ is nondecreasing. It is finite since
$tg_i(t)\le\int_0^t g_i(u)\,du\le C(g)$ for $t>0$.

\begin{samepage}
Every $x\in H$ corresponds to a point $\mathbf p$ with
$s_\alpha(\mathbf p)=1$, so $\mathbf p\in A_\alpha$.
Taking $\mathbf p=\alpha\mathbf U$ gives the random vector
$X=(X_1,\ldots,X_K)$ with $X_i=L_i(Z)$. The inequality below
holds for every $x\in H$, and the equality holds almost surely
for $X$.
\begin{equation}\label{eq:twofacts}
 \sum\limits_{i=1}^{K} f_i(x_i)\ge1,\qquad \sum\limits_{i=1}^{K} f_i(X_i)=1 .
\end{equation}
\end{samepage}

Fix nonparallel $v_i,v_j$. For each $x\in H$ giving equality
on the left of \eqref{eq:twofacts}, retain just $(x_i,x_j)$.
Let $E_{ij}$ consist of the resulting pairs in $D_{ij}$.
The pair $(X_i,X_j)$ falls in any nonempty open rectangle
in $D_{ij}$ with positive probability. Since the equality in
\eqref{eq:twofacts} holds almost surely, every such rectangle
meets $E_{ij}$. Thus $E_{ij}$ is dense in $D_{ij}$.

For $(u,v)\in E_{ij}$, fix one such $x$ with $x_i=u$ and $x_j=v$.
Replace $u,v$ by $u+h,v-h$, keeping the other coordinates fixed.
The sum is unchanged, so the new vector belongs to $H$ whenever
$(u+h,v-h)\in [0,b_i)\times[0,b_j)$. The inequality in
\eqref{eq:twofacts} applies even if no $z$ generates this vector
via the $L_k$.
Cancelling the unchanged terms gives
\[
 f_i(u)+f_j(v)
 =1-\sum\limits_{\substack{k=1\\k\notin\{i,j\}}}^{K} f_k(x_k)
 \le f_i(u+h)+f_j(v-h).
\]
Only the starting point requires equality. The remaining
coordinates cancel and may differ from one starting point to
another. On $I_i\times I_j$ this gives \eqref{eq:move}.
By Lemma~\ref{lem:transfer},
\[
 f_i(x)=c_i+\gamma x\quad(x\in I_i),\qquad
 f_j(y)=c_j+\gamma y\quad(y\in I_j).
\]
Letting $x,y$ decrease to zero shows that $c_i,c_j$ are
nonnegative since both functions are nonnegative.

To determine both intercepts, we want to compare $(u,v)$ with
$(u+v,0)$ and $(0,u+v)$. We therefore need a point of $E_{ij}$
with $u+v<\min\{b_i,b_j\}$. Suppose $b_i\ge b_j$, interchanging
$i,j$ if necessary. At the boundary point $z=-v_i/w_i$ of the
unit disk, $L_i(z)=0$ and $0<L_j(z)<b_j$ since $v_i,v_j$ are
nonparallel. By continuity, $L_i(z)+L_j(z)<b_j$ at some points
inside the disk as well. Thus the points of $D_{ij}$ with
$u+v<b_j$ form a nonempty open set, which must meet $E_{ij}$.

Choose such a pair $(u,v)\in E_{ij}$. In the comparison above,
take $h=v$ and then $h=-u$. Since $f_i(0)=f_j(0)=0$, we obtain
\[
 f_i(u)+f_j(v)\le f_i(u+v),\qquad
 f_i(u)+f_j(v)\le f_j(u+v).
\]
Substituting the two linear expressions gives $c_j\le0$ and
$c_i\le0$, respectively. Thus both intercepts vanish.

We have shown that each nonparallel pair gives two lines
through the origin with the same slope. For parallel $v_i,v_j$,
some $v_k$ is nonparallel to both, so $f_i$ and $f_j$ both
have the slope of $f_k$. Denote the common slope by $\gamma$.
Since the $X_i$ sum to one, \eqref{eq:twofacts} gives
$1=\sum\limits_{i=1}^{K} f_i(X_i)=\gamma$ almost surely.
Thus $f_i(x)=x$, giving $g_i(t)=s_i(t)$ for $0<t<\alpha$.
Letting $t$ increase to $\alpha$ gives
$g_i(\alpha)=0$ by monotonicity and nonnegativity. Finally,
take $p_i=0$ and $p_k=1$ for all $k\ne i$. This point belongs
to $A_\alpha$, and $g_k(1)=0$ for $k\ne i$, so $g_i(0)\ge1$.
\end{proof}

\begin{proof}[\proofname\ of Proposition~\ref{prop:random}]
For all positive weights, \eqref{eq:A} gives $\varphi_\alpha^*=1$
on $A_\alpha$. Since $\Prob(\mathbf P\in\mathcal Z)=0$,
\eqref{eq:valid} gives
$\E\varphi_\alpha^*(\mathbf P)\le\E s_\alpha(\mathbf P)\le\alpha$.
Thus $\varphi_\alpha^*\in\mathcal T_\alpha\subseteq\mathcal T_\alpha^{\mathrm{fin}}$.

For $\varphi\in\mathcal T_\alpha^{\mathrm{fin}}$,
Lemma~\ref{lem:covering} gives $g\in\mathcal G(\varphi)$ with
$C(g)\le\alpha$. Then $\E\varphi(\mathbf P)\le C(g)\le\alpha$
for every joint distribution of p-variables, so the two classes coincide.

Suppose $w_*<1/2$. Since $\varphi\ge\mathbf1_{A_\alpha}$, we
have $g\in\mathcal G(\mathbf1_{A_\alpha})$.
Proposition~\ref{prop:certificates} gives $C(g)\ge\alpha$,
so equality holds and \eqref{eq:unique} yields
\[
 \varphi(\mathbf p)\le\sum\limits_{i=1}^{K}g_i(p_i)=s_\alpha(\mathbf p)
 \qquad(\mathbf p\in(0,1]^K).
\]
Since $\varphi\le1$ and $\varphi_\alpha^*=1$ on $\mathcal Z$,
we obtain $\varphi\le\varphi_\alpha^*$ everywhere. Thus
$\varphi_\alpha^*$ is the greatest element.

Now suppose $w_j=w_*\ge1/2$. For $\mathbf p\in A_\alpha\setminus\mathcal Z$,
all terms in the truncated weighted mean are positive, so
\eqref{eq:A} gives
\[
 w_j(p_j\wedge\alpha)
 <\sum\limits_{i=1}^{K}w_i(p_i\wedge\alpha)\le\alpha/2 .
\]
Thus $p_j\wedge\alpha<\alpha/(2w_j)\le\alpha$, which implies
$p_j<\alpha/(2w_j)$. We can therefore preserve every rejection
of $\Fw$ by rejecting whenever $p_j\le\alpha$ or any p-value
is zero. Denote this rejection region by
$B_{j,\alpha}=\mathcal Z\cup\{\mathbf p:p_j\le\alpha\}$.
Since $\Prob(\mathbf P\in B_{j,\alpha})=\Prob(P_j\le\alpha)\le\alpha$,
we have $\mathbf1_{B_{j,\alpha}}\in\mathcal T_\alpha$.

A greatest element $\varphi$ would dominate both
$\mathbf1_{B_{j,\alpha}}$ and $\varphi_\alpha^*$. Choose $i\ne j$
and $0<t<\min\{\alpha,1-\alpha\}$. Take disjoint events $D$ and $E$
of probabilities $\alpha$ and $t$, respectively. Let $P_j$ equal
$\alpha$ on $D$ and one otherwise, and let $P_i$ equal $t$
on $E$ and one otherwise. All other coordinates equal one.
Since $P_j$ takes the value $\alpha$ with probability $\alpha$
and $P_i$ the value $t$ with probability $t$, both are p-variables.

On $D$, $\varphi(\mathbf P)=1$ because $P_j=\alpha$.
This alone contributes $\alpha$ to the rejection probability.
On $E$, $P_i=t<\alpha$, so
$\varphi(\mathbf P)\ge\varphi_\alpha^*(\mathbf P)>0$.
Thus $\E\varphi(\mathbf P)>\alpha$, a contradiction.
Since $\mathbf P$ takes only three values, neither class has
a greatest element.
\end{proof}

\begin{proof}[\proofname\ of Theorem~\ref{thm:main}]
Suppose $w_*<1/2$ and a Borel set $B$ strictly contains $A_\alpha$.
At every added point, $\mathbf1_B=1>\varphi_\alpha^*$.
By Proposition~\ref{prop:random}, $\mathbf1_B$ cannot belong to
$\mathcal T_\alpha^{\mathrm{fin}}$. Since it equals one on $A_\alpha$,
the level constraint must fail for some $\mathbf P$ taking only
finitely many values. This proves \eqref{eq:maximal}.

Let $G:[0,1]^K\to[0,1]$ be Borel measurable with $G\le\Fw$.
Suppose $G(\mathbf P)$ is a p-variable for every vector $\mathbf P$
of p-variables. Then $A_\alpha\subseteq\{G\le\alpha\}$ and
$V(\{G\le\alpha\})\le\alpha$. By \eqref{eq:maximal},
$\{G\le\alpha\}=\{\Fw\le\alpha\}$ at every level, so $G=\Fw$.
This proves admissibility without requiring $G$ to be nondecreasing.
For equal weights, $w_*=1/K<1/2$ when $K\ge3$.

If $w_j=w_*\ge1/2$, let
$G_j(\mathbf p)=p_j\mathbf1_{\{\mathbf p\notin\mathcal Z\}}$.
This is a p-merging function because it is coordinatewise
nondecreasing and $G_j(\mathbf P)=P_j$ almost surely.
The proof of Proposition~\ref{prop:random} gives
$A_\alpha\subseteq B_{j,\alpha}=\{G_j\le\alpha\}$ at every
level, so $G_j\le\Fw$. For positive p-values with $p_j<1$,
take $\alpha=p_j$. Then $G_j$ rejects, whereas rejection by
$\Fw$ requires $p_j<\alpha$. Thus $G_j(\mathbf p)=\alpha<\Fw(\mathbf p)$,
proving inadmissibility.
\end{proof}

We can also extend \eqref{eq:maximal} to the domain $[0,\infty)^K$
used by \citet{VWW22}. Here $P_i$ may exceed one but must still
satisfy $\Prob(P_i\le t)\le t$ for $0<t<1$.
Let $\tau(\mathbf p)=(p_1\wedge1,\ldots,p_K\wedge1)$.
Truncating at one leaves these probabilities unchanged, so
$\Fw(\tau(\mathbf p))$ defines a p-merging function with
rejection region $\tau^{-1}(A_\alpha)=\{\mathbf p:\tau(\mathbf p)\in A_\alpha\}$.

Suppose $w_*<1/2$ and pick any $\mathbf q$ outside this region.
Then $\mathbf r=\tau(\mathbf q)\notin A_\alpha$. As shown in
the proof of Theorem~\ref{thm:main}, some $\mathbf P$ taking finitely
many values satisfies $\Prob(\mathbf P\in A_\alpha\cup\{\mathbf r\})>\alpha$.
Replace $\mathbf r$ by $\mathbf q$ whenever it occurs. Since
$\mathbf q\ge\mathbf r$ coordinatewise, each component remains
a p-variable. The new vector lies in
$\tau^{-1}(A_\alpha)\cup\{\mathbf q\}$ exactly when the original
one lies in $A_\alpha\cup\{\mathbf r\}$. Thus adding $\mathbf q$
also violates the level constraint on the larger domain.

\begin{remark}
\begin{samepage}
When $w_*=1/2$, we can enlarge $A_\alpha$ without increasing
the maximum rejection probability. In fact, for all positive
weights and $0<\alpha<1$,
\begin{equation}\label{eq:sharp}
 V(A_\alpha)=\frac{\alpha}{\max\{1,2w_*\}}=:\beta .
\end{equation}
\end{samepage}
For $w_*\le1/2$, \eqref{eq:valid} gives the upper bound.
If $w_j=w_*>1/2$, the proof of Proposition~\ref{prop:random}
gives $p_j<\alpha/(2w_j)=\beta$ on $A_\alpha\setminus\mathcal Z$.
Since $\Prob(\mathbf P\in\mathcal Z)=0$, we obtain
$\Prob(\mathbf P\in A_\alpha)\le\Prob(P_j\le\beta)\le\beta$.

To attain the bound, take $\mathbf U$ from \eqref{eq:U} if
$w_*<1/2$. If $w_j=w_*\ge1/2$, take $U_j\sim\Unif(0,1)$ and
set $U_i=1-U_j$ for $i\ne j$. In this case
\[
 \sum\limits_{i=1}^{K} w_i U_i
 = w_j U_j+(1-w_j)(1-U_j)
 = (1-w_j)+(2w_j-1)U_j\le w_j .
\]

Take an event $E$ independent of $\mathbf U$ with $\Prob(E)=\beta$.
Set $\mathbf P=\beta\mathbf U$ on $E$ and $\mathbf P=\mathbf1$ otherwise.
For $0<t<1$, $\Prob(P_i\le t)=\beta\Prob(U_i\le t/\beta)=\min\{t,\beta\}\le t$,
so each $P_i$ is a p-variable. On $E$, each $P_i\le\beta\le\alpha$
and the weighted mean is at most $\beta\max\{1/2,w_*\}=\alpha/2$.
Since $\mathbf1\notin A_\alpha$, \eqref{eq:A} gives
$\Prob(\mathbf P\in A_\alpha)=\Prob(E)=\beta$.

We call $\Fw$ precise if $V(A_\alpha)=\alpha$ at every level \citep[Section~2, p.~353]{VWW22}.
By \eqref{eq:sharp}, this holds exactly when $w_*\le1/2$
\citep[see also][Remark~5.3, Eq.~(14)]{VWW22}.
At $w_j=1/2$, $\Fw$ is precise but inadmissible. The proof of
Theorem~\ref{thm:main} gives $A_\alpha\subsetneq B_{j,\alpha}$
at every level. Yet $\alpha=V(A_\alpha)\le V(B_{j,\alpha})\le\alpha$
since $G_j$ is a p-merging function.

At this boundary, the uniqueness on $(0,1]$ in
Proposition~\ref{prop:certificates} also fails.
By the bound before Lemma~\ref{lem:covering}, $C(g)\ge V(A_\alpha)=\alpha$
for all $g\in\mathcal G(\mathbf1_{A_\alpha})$.
Take $g$ as in \eqref{eq:unique} with $g_i(0)=1$. Set
$\widetilde g_i(0)=1$ and
$\widetilde g_i(t)=\mathbf1_{\{i=j\}}\mathbf1_{\{t\le\alpha\}}$
for $t>0$. Since $2w_i\le1$, the $g_i$ and $\widetilde g_i$ are nonincreasing.
They sum to at least one on $A_\alpha$ and $B_{j,\alpha}$, respectively.
Both belong to $\mathcal G(\mathbf1_{A_\alpha})$ and
$C(g)=C(\widetilde g)=\alpha$, yet $g_j(t)<\widetilde g_j(t)$ for $0<t\le\alpha$.

Now suppose each $U_i$ is uniform on $(0,1)$ and their weighted sum
equals $1/2$ almost surely.
Since $w_j=1/2$, $1-U_j$ is the weighted mean of the other $U_i$
with weights $2w_i$. Jensen's inequality gives
\[
 (1-U_j)^2
 =\biggl(\sum\limits_{\substack{i=1\\i\ne j}}^{K}2w_iU_i\biggr)^2
 \le\sum\limits_{\substack{i=1\\i\ne j}}^{K}2w_iU_i^2 .
\]
Both sides have expectation $1/3$, so equality holds almost surely.
Strict convexity of the square and positivity of the weights give $U_i=1-U_j$ almost surely
for all $i\ne j$. This determines the joint distribution uniquely.
Put $X_i=b_i(1-U_i)$. Each pair $(X_i,X_k)$ lies on a line
almost surely. Rectangles disjoint from this line have probability
zero, so this distribution cannot establish density of the
equality points in a planar open set.
\end{remark}

\section*{Acknowledgments}
This work was supported by the University of Science and Technology of
China--Xinjiang Normal University Counterpart Cooperation and Development
Joint Fund [grant number KY2040002501] and the National Natural Science
Foundation of China [grant numbers 12401373, 12231017 and 72293573].

\section*{Data availability}
No data were used for the research described in this article.


\clearpage
\begin{thebibliography}{11}
\raggedright
\bibitem[Choi and Kim(2023)]{CK23}
Choi, W., Kim, I., 2023. Averaging p-values under exchangeability. Stat.
Probab. Lett. 194, 109748.
\url{https://doi.org/10.1016/j.spl.2022.109748}.

\bibitem[Clerico(2026)]{C26}
Clerico, E., 2026. A simple geometric proof for the characterisation of
$e$-merging functions. Stat. Probab. Lett. 236, 110750.
\url{https://doi.org/10.1016/j.spl.2026.110750}.

\bibitem[Devroye and Letac(2015)]{DL15}
Devroye, L., Letac, G., 2015. Copulas with prescribed correlation matrix,
in: Donati-Martin, C., Lejay, A., Rouault, A. (Eds.), In Memoriam Marc Yor
-- S{\'e}minaire de Probabilit{\'e}s XLVII. Springer, Cham. volume
2137 of \textit{Lecture Notes in Mathematics}, pp. 585--601.
\url{https://doi.org/10.1007/978-3-319-18585-9_25}.

\bibitem[Embrechts and H{\"o}ing(2006)]{EH06}
Embrechts, P., H{\"o}ing, A., 2006. Extreme {VaR} scenarios in higher
dimensions. Extremes 9, 177--192.
\url{https://doi.org/10.1007/s10687-006-0027-6}.

\bibitem[Gasparin et~al.(2025)Gasparin, Wang and Ramdas]{GWR25}
Gasparin, M., Wang, R., Ramdas, A., 2025. Combining exchangeable
P-values. Proc. Natl. Acad. Sci. U.S.A. 122, e2410849122.
\url{https://doi.org/10.1073/pnas.2410849122}.

\bibitem[Leonetti and Schwaiger(2020)]{LS20}
Leonetti, P., Schwaiger, J., 2020. The general linear equation on open
connected sets. Acta Math. Hung. 161, 201--211.
\url{https://doi.org/10.1007/s10474-019-00987-6}.

\bibitem[Perlman and Wellner(2011)]{PW11}
Perlman, M.D., Wellner, J.A., 2011. Squaring the circle and cubing the
sphere: Circular and spherical copulas. Symmetry 3, 574--599.
\url{https://doi.org/10.3390/sym3030574}.

\bibitem[Vovk et~al.(2022)Vovk, Wang and Wang]{VWW22}
Vovk, V., Wang, B., Wang, R., 2022. Admissible ways of merging p-values
under arbitrary dependence. Ann. Stat. 50, 351--375.
\url{https://doi.org/10.1214/21-AOS2109}.

\bibitem[Vovk and Wang(2020)]{VW20}
Vovk, V., Wang, R., 2020. Combining p-values via averaging. Biometrika
107, 791--808.
\url{https://doi.org/10.1093/biomet/asaa027}.

\bibitem[Wang and Wang(2016)]{WW16}
Wang, B., Wang, R., 2016. Joint mixability. Math. Oper. Res. 41, 808--826.
\url{https://doi.org/10.1287/moor.2015.0755}.

\bibitem[Xu and Ramdas(2027)]{XR}
Xu, Z., Ramdas, A., 2027. More powerful multiple testing under dependence
via randomization. Bernoulli 33, 631--656.
\url{https://doi.org/10.3150/26-BEJ2016}.

\end{thebibliography}
\end{document}